\documentclass[11pt]{article}
\usepackage[T1]{fontenc}
\usepackage[utf8]{inputenc}
\usepackage[english]{babel}
\usepackage{lmodern,microtype}
\usepackage[margin=1in]{geometry}
\usepackage{amsmath,amssymb,amsthm,mathtools,booktabs}
\usepackage[numbers,sort&compress]{natbib}
\usepackage[colorlinks=true,linkcolor=blue,citecolor=blue,urlcolor=blue,
 pdftitle={Explicit matrix zeta functions and reconstruction of finite curvilinear schemes},
 pdfauthor={Camilo Arias, Alexander Quintero Velez, Juan D. Velez}]{hyperref}
\newtheorem{theorem}{Theorem}[section]
\newtheorem{lemma}[theorem]{Lemma}
\newtheorem{proposition}[theorem]{Proposition}
\newtheorem{corollary}[theorem]{Corollary}
\theoremstyle{definition}

\newtheorem{example}[theorem]{Example}
\theoremstyle{remark}

\DeclareMathOperator{\End}{End}
\DeclareMathOperator{\Aut}{Aut}

\DeclareMathOperator{\GL}{GL}
\DeclareMathOperator{\Mat}{Mat}

\DeclareMathOperator{\Hom}{Hom}
\DeclareMathOperator{\Fix}{Fix}
\DeclareMathOperator{\Spec}{Spec}
\DeclareMathOperator{\Supp}{Supp}
\DeclareMathOperator{\length}{length}

\DeclareMathOperator{\Jac}{Jac}
\newcommand{\lcmop}{\operatorname{lcm}}
\newcommand{\F}{\mathbb F}
\newcommand{\Q}{\mathbb Q}
\newcommand{\C}{\mathbb C}
\newcommand{\Z}{\mathbb Z}
\newcommand{\A}{\mathbb A}
\newcommand{\PP}{\mathbb P}
\newcommand{\m}{\mathfrak m}

\newcommand{\cD}{\mathcal D}
\newcommand{\one}{\mathbf 1}
\numberwithin{equation}{section}
\title{Explicit matrix zeta functions and reconstruction\\of finite curvilinear schemes}
\author{Camilo Arias\thanks{Email: \href{mailto:carias0@unal.edu.co}{carias0@unal.edu.co}.}
\quad Alexander Quintero V\'elez\thanks{Email: \href{mailto:aquinte2@unal.edu.co}{aquinte2@unal.edu.co}.}
\quad Juan D. V\'elez\thanks{Corresponding author. Email: \href{mailto:jdvelez@unal.edu.co}{jdvelez@unal.edu.co}.}\\[5pt]
\small Escuela de Matem\'aticas, Universidad Nacional de Colombia\\
\small Sede Medell\'in, Colombia}
\date{}
\begin{document}
\maketitle
\begin{abstract}
We give an explicit rational factorization of matrix zeta functions of
finite curvilinear schemes and prove exact reconstruction theorems from
these functions. For $D=\Spec R$ over $\F_q$, let $Z_n(D,T)$ be the
Hasse--Weil zeta function of its scheme of $n$-dimensional representations.
We express $Z_n(D,T)$ as a finite product of factors $1-q^{jd}T^d$ and
construct their integer exponents from Frobenius cycles on finite sets
of decorated partitions. The proof is independent of general rationality
theorems and uses no cohomology. On the inverse side, we prove that
$Z_n(D,T)$ determines, and is determined by,
$\Spec(R/\Jac(R)^n)$ up to isomorphism. We also show that the counts
over $\F_{q^r}$ in matrix sizes $n$ with $nr\le B$ determine exactly
the numbers of closed points of degree $d$ and local length at least
$h$ with $dh\le B$. The recovery is explicit, and every boundary
observation can be necessary.
\end{abstract}
\section{Introduction}\label{sec:intro}
We establish an explicit rational factorization and exact reconstruction
theorems for the matrix zeta functions of finite curvilinear schemes.
The factorization computes both the factors and their integer exponents
by a direct argument independent of general rationality theorems
(Theorem~\ref{thm:zeta-rational-final}). The inverse results recover the
radical truncation from one zeta function and characterize exactly the
information in a finite table of counts
(Theorems~\ref{thm:single} and~\ref{thm:inverse}).

These results address a basic limitation of ordinary point counting.
A finite scheme and its reduction have the same points over every field
extension, so their usual Hasse--Weil zeta functions coincide. Matrix
points can detect the nilpotent structure, and our inverse theorems
identify precisely how much of it they determine.

Fix a finite field $\F_q$. A finite curvilinear scheme $D$ has coordinate
algebra
\begin{equation}\label{eq:base-divisor}
 R=\Gamma(D,\mathcal O_D)\simeq
 \prod_{i=1}^s\F_{q^{e_i}}[t_i]/(t_i^{a_i}),
\end{equation}
where $e_i$ and $a_i$ are the residue degree and local length at the
$i$th closed point. Finite subschemes of smooth curves are the basic
examples. For $n,r\ge1$, put $K_r=\F_{q^r}$ and define
\begin{equation}\label{eq:intro-rep}
 \begin{split}
 X_{D,n}(K)&=\Hom_{K\text{-alg}}
       (R\otimes_{\F_q}K,\Mat_n(K)),\\
 N_{n,r}(D)&=\#X_{D,n}(K_r),\qquad
 Z_n(D,T)=\exp\left(\sum_{r\ge1}N_{n,r}(D)\frac{T^r}{r}\right).
 \end{split}
\end{equation}
Homomorphisms are unital, and representations are counted in a specified
basis. The functor $X_{D,n}$ is an affine scheme of finite type; $Z_n$
is its Hasse--Weil zeta function. The direct and inverse results are stated next.

\paragraph{Independent rationality proof and explicit factorization
(Theorem~\ref{thm:zeta-rational-final}).}
Put $L=\lcmop(e_1,\ldots,e_s)$, with $L=1$ for the empty scheme. We prove
\begin{equation}\label{eq:intro-product}
 Z_n(D,T)=\prod_{j=0}^{n(n-1)}\prod_{d\mid L}
       (1-q^{jd}T^d)^{-b_{j,d}},\qquad b_{j,d}\in\Z.
\end{equation}
Qualitative rationality already follows from Dwork's theorem
\cite{Dwork1960}. Our contribution here is the direct construction of
the integral exponents: Frobenius acts on finite sets of decorated
partitions, and $b_{j,d}$ is an explicit integral combination of the
numbers of its cycles of length $d$. This proof is independent of
general rationality theorems and does not use cohomology, including
\'etale cohomology.

\paragraph{Reconstruction from one zeta function
(Theorem~\ref{thm:single}).}
Write $D_{\le n}=\Spec(R/\Jac(R)^n)$. For any two finite curvilinear
schemes over $\F_q$,
\begin{equation}\label{eq:intro-inverse}
 Z_n(D,T)=Z_n(D',T)
 \quad\Longleftrightarrow\quad D_{\le n}\simeq D'_{\le n}.
\end{equation}
Thus $Z_n$ is a complete invariant within the class whose local lengths
are at most $n$. For a divisor $D=\sum_i a_i[p_i]$ on a smooth curve,
the truncation is $\sum_i\min(a_i,n)[p_i]$. The reconstruction concerns
the abstract finite scheme, not its embedding or its ambient curve.
The proof recovers successive multiplicity layers from Taylor
coefficients at $1$ of the orbit-counting polynomials.

\paragraph{Reconstruction from finitely many counts
(Theorem~\ref{thm:inverse}).}
Let $\eta_{d,h}(D)$ count closed points of degree $d$ and local length
at least $h$. For each integer $B\ge1$,
\[
 \begin{split}
 &N_{n,r}(D)=N_{n,r}(D')\quad\text{for all }nr\le B\\
 &\qquad\Longleftrightarrow\quad
 \eta_{d,h}(D)=\eta_{d,h}(D')\quad\text{for all }dh\le B.
 \end{split}
\]
An explicit M\"obius inversion recovers these integers from the counts.
The range is sharp: each individual observation on $nr=B$ can be
necessary when the number of support points is unrestricted
(Proposition~\ref{prop:indispensable}).

\paragraph{Relation to previous work.}
For $R=\F_q[t]/(P)$, matrix points are solutions of $P(A)=0$.
Their counts go back to Hodges \cite{Hodges} and Hua
\cite[Theorem~3.1]{Hua}; the partition and centralizer formulas
\cite{Macdonald} and fixed-type polynomiality
\cite{Green,EickVaughanLee} are classical. We use these structures to
solve the inverse problem. To our knowledge, the complete invariant
\eqref{eq:intro-inverse} and the exact finite-table reconstruction have
not previously been established for finite curvilinear schemes.
Related work of Huang \cite{Huang} and Huang, Ono and Saad \cite{HOS}
studies series of normalized matrix counts summed over all matrix sizes.
Here the size is fixed and the zeta variable records the extension
degree.

The reconstruction theorem yields a sharp minimum-degree formula for
linearly equivalent divisors on a fixed projective curve
(Section~\ref{sec:inverse-examples}). A final section explains why the
curvilinear hypothesis matters. For a local Gorenstein algebra with
rational residue field, we compute the exact first difference from its
socle quotient (Theorem~\ref{thm:socle-visibility}), using the
essential-socle argument of Bergman \cite[Lemma~10]{BergmanCommuting}.
Explicit intersections on singular curves then show that the
radical-truncation conclusion fails outside the curvilinear class.

\section{Local algebras and orbit polynomials}\label{sec:modules}

\subsection{The curvilinear local model}
A finite $\F_q$-scheme $D$ is \emph{curvilinear} if each local ring
$(A,\mathfrak n,\mathbf k)$ satisfies
$\dim_{\mathbf k}\mathfrak n/\mathfrak n^2\le1$. We allow the empty
scheme, with $N_{n,r}(\varnothing)=0$ and $Z_n(\varnothing,T)=1$
for $n\ge1$. Unless indicated otherwise, $D$ is nonempty.

\begin{proposition}\label{prop:local-model}
A finite $\F_q$-scheme is curvilinear if and only if
\begin{equation}\label{eq:curvilinear-product}
 R=\Gamma(D,\mathcal O_D)\simeq
 \prod_{i=1}^s\mathcal O_{D,p_i}
 \simeq\prod_{i=1}^s\kappa(p_i)[t_i]/(t_i^{a_i}),
 \qquad a_i=\length_{\mathcal O_{D,p_i}}\mathcal O_{D,p_i}.
\end{equation}
The first decomposition is canonical; the second requires choices of
local parameters. The case $a_i=1$ is a field.
\end{proposition}
\begin{proof}
A finite scheme is affine, and its Artinian coordinate algebra is the
product of its localizations at the finitely many maximal ideals.
Consider one factor $(A,\mathfrak n,\mathbf k)$ and put $Q=|\mathbf k|$.
The roots of $u^Q-u$ in $A$ form a coefficient field. To see existence,
choose any lift $v$ of an element of $\mathbf k$. For large $k$,
$w=v^{Q^k}$ satisfies $w^Q-w=(v^Q-v)^{Q^k}=0$, since the error is
nilpotent. Two roots with the same residue differ by a nilpotent $z$
with $z^Q=z$, hence coincide. Addition and multiplication preserve
the roots, so reduction identifies them with $\mathbf k$; this
coefficient field contains the given copy of $\F_q$.

If $\mathfrak n/\mathfrak n^2=0$, Nakayama gives $\mathfrak n=0$.
Otherwise choose $t$ spanning that quotient; Nakayama gives
$\mathfrak n=(t)$. Let $a$ be its nilpotency index. Successive reduction
modulo $(t)$ shows that $1,t,\ldots,t^{a-1}$ span $A$ over $\mathbf k$.
In a nonzero linear relation, the term of smallest degree would give
$t^j$ times a unit equal to zero for some $j<a$, a contradiction.
Thus $A\simeq\mathbf k[t]/(t^a)$ and its composition length is $a$.
The converse follows by computing the cotangent spaces of these rings.
\end{proof}

In particular $\dim_{\F_q}A_i=e_i a_i$, whereas
$\length_{A_i}A_i=a_i$. For $a_i>1$ the zero-dimensional local scheme
is not regular. Every finite closed subscheme of a smooth curve is an
effective Cartier divisor: its local ideal in a discrete valuation
ring is a power of the maximal ideal \cite[Tags 0B8Y, 0B9D]{Stacks}.
This proves the motivating smooth-curve case of the proposition.

The condition is intrinsic to the intersection scheme, not to an
ambient curve. If $A=B/I$ is a finite local quotient of a curve ring
$(B,\mathfrak m)$, then
\begin{equation}\label{eq:quotient-cotangent}
 \mathfrak n_A/\mathfrak n_A^2\simeq\mathfrak m/(\mathfrak m^2+I).
\end{equation}
For a finite $D=V(f_1,\ldots,f_h)\subset\A^v$, curvilinearity is
equivalent to the Jacobian having rank at least $v-1$ at every geometric
point. This follows from the tangent-space description and perfection
of $\F_q$.
For example the singular curves $V(z,y^2-x^3)$ and $V(y,z^2-x^3)$
over $\F_5$ have intersection algebra $\F_5[x]/(x^3)$.
A finite curvilinear scheme always embeds as a divisor in
$\coprod_i\A^1_{\kappa(p_i)}$. A prescribed projective embedding can
also be placed inside a smooth projective curve by successive
hypersurface sections \cite[Theorem~1.2 and Corollary~1.6]{Wutz}.
In the latter construction the resulting complete intersection is
geometrically connected, hence geometrically integral because it is
smooth. No such realization is needed for the counting arguments.

\subsection{Base extension and primary partitions}\label{sec:splitting}
Let $\Omega_i=\Hom_{\F_q\text{-alg}}(\kappa(p_i),\overline{\F}_q)$.
Arithmetic Frobenius $\sigma$ acts on $\Omega_i$ in a cycle of length
$e_i$. The cycles of $\sigma^r$ correspond to the closed points over
$p_i$ after extension to $K_r$. Thus there are
$g_i(r)=\gcd(e_i,r)$ such points, each of relative degree $e_i/g_i(r)$.
Indeed the orbit length is the least positive $v$ with $e_i\mid rv$.
Writing $B_r=\Supp(D_{K_r})$, we obtain
\begin{equation}\label{eq:local-factors}
 R\otimes K_r\simeq\prod_{b\in B_r}\kappa(b)[t_b]/(t_b^{a_b}),
 \qquad
 d_b=[\kappa(b):K_r]=\frac{e_i}{\gcd(e_i,r)},\quad a_b=a_i
 \quad(b\text{ above }p_i).
\end{equation}

The decomposition also follows by tensoring each coefficient field
with $K_r$ \cite[Chapter~2]{LidlNiederreiter}.

For a presentation $R=\F_q[z_1,\ldots,z_v]/I$, the scheme $X_{D,n}$
is cut out in $v$ copies of $\Mat_n$ by the commutators and the matrix
entries of generators of $I$. For every commutative $\F_q$-algebra $K$
its points are the unital maps in \eqref{eq:intro-rep}. Over a field,
they are precisely the $R\otimes K$-module structures on $K^n$.
Conjugacy by $\GL_n(K)$ is exactly module isomorphism, since an
invertible $S$ intertwines the coordinate matrices precisely when it
is module-linear.

For a partition $\lambda$ write $|\lambda|$ for its size,
$\ell(\lambda)$ for its number of parts, and $m_v(\lambda)$ for the
multiplicity of $v$. Empty partitions have all these quantities zero.
Let $\cD_r$ consist of the data $\Lambda=(\lambda^{(b)})_{b\in B_r}$
with
\begin{equation}\label{eq:count-dimension}
 \lambda^{(b)}_1\le a_b,\qquad \sum_b d_b|\lambda^{(b)}|=n.
\end{equation}
A bound on the largest part is vacuous for an empty partition.

\begin{proposition}[Classical primary classification]\label{thm:module-classification}
The conjugacy classes of $X_{D,n}(K_r)$ are indexed by $\cD_r$.
The module of type $\Lambda$ is
\begin{equation}\label{eq:module-D}
 M_\Lambda=\bigoplus_{b\in B_r}\bigoplus_j
       \kappa(b)[t_b]/(t_b^{\lambda^{(b)}_j}).
\end{equation}
\end{proposition}
\begin{proof}
The orthogonal idempotents in \eqref{eq:local-factors} decompose any
module into its primary components. Each is a vector space over
$\kappa(b)$ with a nilpotent operator annihilated by $t_b^{a_b}$.
The structure theorem over $\kappa(b)[t_b]$ gives exactly the indicated
partitions \cite{Lang}. Conversely every datum satisfying
\eqref{eq:count-dimension} gives an $n$-dimensional module. Uniqueness
of the primary partitions proves the assertion.
\end{proof}

A simultaneous representative can be obtained without choosing a
global algebra generator. If $z_j$ maps locally to
$\sum_h c_{j,b,h}t_b^h$, its action on a block of length $v$ is
$\sum_{h=0}^{v-1}J_v^h\otimes L_{c_{j,b,h}}$, where $J_v$ has ones
on the first subdiagonal and $L_c$ represents multiplication by $c$
on $\kappa(b)$ in a fixed $K_r$-basis.

\subsection{Automorphism orders}
Set
\begin{equation}\label{eq:S-lambda}
 S(\lambda)=\sum_{u,w}\min(\lambda_u,\lambda_w)
           =\sum_{h\ge1}(\lambda'_h)^2.
\end{equation}
The second equality counts the triples $(u,w,h)$ with
$h\le\min(\lambda_u,\lambda_w)$.

\begin{lemma}[Local automorphism formula]\label{thm:local-aut}
If $M_\lambda=\bigoplus_j\mathbf k[t]/(t^{\lambda_j})$ and
$Q_0=|\mathbf k|$, then
\begin{equation}\label{eq:local-aut}
 |\Aut(M_\lambda)|=Q_0^{S(\lambda)}
      \prod_{v\ge1}\prod_{l=1}^{m_v(\lambda)}(1-Q_0^{-l}).
\end{equation}
\end{lemma}
\begin{proof}
A homomorphism $\mathbf k[t]/(t^c)\to\mathbf k[t]/(t^e)$ is determined
by the image of $1$, which has $Q_0^{\min(c,e)}$ choices. Hence
$|\End(M_\lambda)|=Q_0^{S(\lambda)}$.
Order distinct block lengths decreasingly. Reduction modulo $t$ of
an endomorphism is block lower triangular: a map from a shorter block
into a longer one has image divisible by a positive power of $t$.
An endomorphism is invertible exactly when each diagonal block modulo
$t$ is invertible, by Nakayama. The diagonal block associated with
length $v$ is an arbitrary matrix of order $m_v(\lambda)$ over
$\mathbf k$, and its fraction of invertible choices is
$\prod_{l=1}^{m_v(\lambda)}(1-Q_0^{-l})$.
These diagonal reductions are independent and have equal numbers of
lifts. Multiplying the fractions proves \eqref{eq:local-aut}.
\end{proof}
This is the standard formula for finite modules over a discrete
valuation ring \cite[Chapter~II, \S1]{Macdonald}.
Different primary components have no nonzero homomorphisms between
them, since their orthogonal idempotents act differently. Thus their
automorphism groups multiply. Put
\begin{equation}\label{eq:Gn-definition}
 G_n(x)=x^{\binom n2}\prod_{l=1}^n(x^l-1)
       =\sum_{s=0}^{n^2}\gamma_{n,s}x^s,
 \qquad G_n(q^r)=|\GL_n(K_r)|.
\end{equation}

Orbit--stabilizer now gives the contribution
\begin{equation}\label{eq:CD-qr}
 C_\Lambda(q^r)=
 \frac{G_n(q^r)}{\displaystyle\prod_b
  q^{rd_bS(\lambda^{(b)})}
  \prod_{v\ge1}\prod_{l=1}^{m_v(\lambda^{(b)})}(1-q^{-rd_bl})}.
\end{equation}

\subsection{Integral orbit polynomials}\label{sec:orbit-polynomials}
Define
\[
 \tau(\lambda)=\sum_v\binom{m_v(\lambda)+1}{2},\qquad
 \kappa(\lambda)=S(\lambda)-\tau(\lambda),\qquad
 N(\Lambda)=\binom n2-\sum_b d_b\kappa(\lambda^{(b)}).
\]

\begin{lemma}\label{lem:partition-estimate}
For every partition $\lambda$, $\kappa(\lambda)\le\binom{|\lambda|}{2}$.
Consequently $N(\Lambda)\ge0$.
\end{lemma}
\begin{proof}
Induct on $u=|\lambda|$. The assertion is immediate for $u\le1$.
Let $s$ be the smallest part, occurring $a$ times, and let
$m=\ell(\lambda)$. Remove one box from a row of length $s$, discarding
that row when $s=1$, and call the resulting partition $\mu$.
Only column $s$ changes, so $S(\lambda)-S(\mu)=2m-1$.
If $s=1$, then $\tau(\lambda)-\tau(\mu)=a$ and $u\ge2m-a$.
If $s>1$, a new part $s-1$ appears, giving
$\tau(\lambda)-\tau(\mu)=a-1$ and $u\ge2m$.
In both cases $\kappa(\lambda)-\kappa(\mu)\le u-1$, which completes
the induction.

Put $n_b=d_b|\lambda^{(b)}|$. Since
$d\binom{u}{2}\le\binom{du}{2}$ for $d,u\ge0$,
\[
 \sum_b d_b\kappa(\lambda^{(b)})
 \le\sum_b\binom{n_b}{2}\le\binom{\sum_b n_b}{2}=\binom n2.
\]
This proves the second assertion.
\end{proof}

\begin{theorem}[Orbit polynomials and the counting formula]
\label{thm:CD-polynomial}\label{thm:counting-formula}
For every $\Lambda\in\cD_r$,
\begin{equation}\label{eq:count-CD}
 C_\Lambda(x)=x^{N(\Lambda)}
 \frac{\prod_{l=1}^n(x^l-1)}
 {\prod_b\prod_{v\ge1}\prod_{l=1}^{m_v(\lambda^{(b)})}(x^{d_bl}-1)}
 \in\Z[x],
\end{equation}
with
\begin{equation}\label{eq:count-degree}
 \deg C_\Lambda=n^2-\sum_b d_bS(\lambda^{(b)})\le n(n-1).
\end{equation}
Moreover
\begin{equation}\label{eq:master-count}
 N_{n,r}(D)=F_{D,n,r}(q^r),\qquad
 F_{D,n,r}(x):=\sum_{\Lambda\in\cD_r}C_\Lambda(x)\in\Z[x].
\end{equation}
\end{theorem}
\begin{proof}
The preceding lemma treats the power of $x$. To prove divisibility
of the remaining products, fix a cyclotomic polynomial $\Phi_m(x)$.
Its exponent in the denominator of \eqref{eq:count-CD} is
\[
 E_m=\sum_{b,v}\left\lfloor
        \frac{\gcd(m,d_b)m_v(\lambda^{(b)})}{m}\right\rfloor
 \le\frac1m\sum_b d_b\ell(\lambda^{(b)})\le\frac nm.
\]
As an integer, $E_m$ is at most $\lfloor n/m\rfloor$, its exponent
in the numerator. This proves polynomiality in $\Z[x]$.
Computing degrees in \eqref{eq:count-CD} gives the equality in
\eqref{eq:count-degree}. The inequality follows from
$S(\lambda)\ge|\lambda|$ and \eqref{eq:count-dimension}.
Finally \eqref{eq:CD-qr} is exactly \eqref{eq:count-CD} at $x=q^r$.
Summing over the disjoint conjugacy classes proves \eqref{eq:master-count}.
\end{proof}

\subsection{Periodic counting polynomials}\label{sec:period}
\begin{corollary}[Periodicity]\label{thm:periodic-polynomial}
The polynomial $F_{D,n,r}$ depends only on $\gcd(r,L)$, where
$L=\lcmop_i e_i$. In particular its coefficients have period dividing
$L$, and
\begin{equation}\label{eq:periodic-coefficients}
 F_{D,n,r}(x)=\sum_{j=0}^{n(n-1)}A_j(r)x^j,\qquad A_j(r)\in\Z.
\end{equation}
\end{corollary}
\begin{proof}
Formula \eqref{eq:local-factors} shows that $\gcd(r,L)$ determines the
numbers, degrees and local lengths of all the factors over $K_r$.
It therefore determines the partition sum. Empty sums are zero.
\end{proof}
We also write $F_{\bar r}=F_{D,n,r}$ when $D,n$ are fixed.
For the empty scheme we set $L=1$ and all counting polynomials to zero.

\section{An explicit zeta factorization}\label{sec:counting-series-zeta}
Fix $D,n$ and write $a_r=N_{n,r}(D)$ and $J_n=n(n-1)$.
The periodicity just proved makes the ordinary counting series rational:
\begin{equation}\label{eq:N-explicit}
 \mathcal N_{D,n}(T):=\sum_{r\ge1}a_rT^r
 =\sum_{j=0}^{J_n}
       \frac{\sum_{\rho=1}^L A_j(\rho)(q^jT)^\rho}
            {1-(q^jT)^L}.
\end{equation}
Here $\rho=L$ represents the zero residue class. The identity follows
by summing $r=\rho+kL$ geometrically. However,
$T(\log Z_n)'=\mathcal N_{D,n}$ does not by itself prove rationality
of $Z_n$. For example $\exp(T/(1-T))$ has a rational logarithmic
derivative but is not rational. We now exhibit the required integral
cycle multiplicities.

\subsection{Decorated partitions and Frobenius}
The normalized orbit sum is the rational function
\begin{equation}\label{eq:Hr-definition}
 H_r(x)=\sum_{\Lambda\in\cD_r}\prod_{b\in B_r}
 \frac{x^{-d_bS(\lambda^{(b)})}}
 {\prod_{v\ge1}\prod_{l=1}^{m_v(\lambda^{(b)})}(1-x^{-d_bl})}.
\end{equation}
It is also a formal power series in $x^{-1}$. Directly from the orbit
formula, as an identity of rational functions,
\begin{equation}\label{eq:formal-identity-direct}
 F_{\bar r}(x)=G_n(x)H_r(x),\qquad
 H_r(q^r)=\frac{N_{n,r}(D)}{|\GL_n(K_r)|}.
\end{equation}
No interpolation is needed for this identity.

At a geometric point above $p_i$, a decoration is a pair
$\pi=(\lambda,(c_{v,l}))$, where $\lambda_1\le a_i$ and
$c_{v,l}\ge0$ for $v\ge1$, $1\le l\le m_v(\lambda)$.
The empty partition has no parameters. Define
\[
 w_1(\pi)=|\lambda|,\qquad
 w_2(\pi)=S(\lambda)+\sum_{v,l}l c_{v,l}.
\]
Let $\Omega=\coprod_i\Omega_i$ be the geometric support, with the
Frobenius permutation $\sigma$. For $k\ge0$, let $\mathcal S_k$ be
the set of assignments of a permitted decoration $\phi(\alpha)$ to
each $\alpha\in\Omega$, with
\begin{equation}\label{eq:Sk-dimension}
 \sum_{\alpha\in\Omega}w_1(\phi(\alpha))=n,
 \qquad \sum_{\alpha\in\Omega}w_2(\phi(\alpha))=k.
\end{equation}
These sets are finite: every partition has size at most $n$, and every
parameter is bounded by $k$. Frobenius acts by
$(\sigma\phi)(\alpha)=\phi(\sigma^{-1}\alpha)$; it preserves the
conditions and has order dividing $L$. Set
$g_k(r)=|\Fix(\sigma^r\mid\mathcal S_k)|$.

\begin{lemma}\label{prop:Hr-fixed-points}
In $\Z[[x^{-1}]]$,
\begin{equation}\label{eq:Hr-fixed-points}
 H_r(x)=\sum_{k\ge0}g_k(r)x^{-k}.
\end{equation}
\end{lemma}
\begin{proof}
A fixed assignment is constant on each $\sigma^r$-cycle. A cycle
corresponding to $b\in B_r$ has length $d_b$, so a constant decoration
on it contributes $d_b|\lambda|$ to the first weight and
$d_b(S(\lambda)+\sum_{v,l}l c_{v,l})$ to the second. On the other hand,
expanding each local denominator in \eqref{eq:Hr-definition} by
\[
 (1-x^{-d_bl})^{-1}=\sum_{c\ge0}x^{-d_blc}
\]
gives exactly these choices, each with coefficient one. The first
weight is the admissibility condition; the second is the exponent of
$x^{-1}$. This is a bijection for each coefficient.
\end{proof}

Comparing coefficients in \eqref{eq:formal-identity-direct} gives
\begin{equation}\label{eq:Aj-from-gk}
 A_j(r)=\sum_{k=0}^{n^2-j}\gamma_{n,j+k}g_k(r)
       \qquad(0\le j\le J_n).
\end{equation}
All sums here are finite. Indeed $S(\lambda)\ge|\lambda|$ also implies
$\mathcal S_k=\varnothing$ for $k<n$. The coefficients of all negative
powers in $G_nH_r$ vanish because it is a polynomial.

\subsection{Cycle products and integral exponents}
For a finite permutation $f$ with $o_d$ cycles of length $d$,
\begin{equation}\label{eq:fixed-det}
 \exp\left(\sum_{r\ge1}|\Fix(f^r)|\frac{u^r}{r}\right)
   =\prod_d(1-u^d)^{-o_d}.
\end{equation}
This follows from $|\Fix(f^r)|=\sum_{d\mid r}d o_d$ and
$\sum_{v\ge1}u^{dv}/v=-\log(1-u^d)$.
Equivalently the product is $\det(I-u\Sigma_f)^{-1}$ for the
permutation operator on the vector space with basis the finite set.
This standard fixed-point identity is part of the cyclic Burnside-ring
and necklace formalism \cite{DressSiebeneicher}.

\begin{theorem}[Rationality with explicit exponents]
\label{thm:zeta-rational-final}
Let $o_{k,d}$ be the number of $\sigma$-cycles of length $d$ on
$\mathcal S_k$, and put
\begin{equation}\label{eq:bjd}
 b_{j,d}=\sum_{k=0}^{n^2-j}\gamma_{n,j+k}o_{k,d}
       \in\Z\qquad(0\le j\le J_n,\ d\mid L).
\end{equation}
Then
\begin{equation}\label{eq:zeta-cycle-final}
 Z_n(D,T)=\prod_{j=0}^{J_n}\prod_{d\mid L}
                 (1-q^{jd}T^d)^{-b_{j,d}}\in\Q(T).
\end{equation}
The numerator and denominator can be chosen in $\Z[T]$, with constant
term one. Equivalently, writing $\Sigma_k$ for the permutation operator
on $\C[\mathcal S_k]$,
\[
 Z_n(D,T)=\prod_{j=0}^{J_n}\prod_{k=0}^{n^2-j}
                 \det(I-q^jT\Sigma_k)^{-\gamma_{n,j+k}}.
\]
\end{theorem}
\begin{proof}
Insert \eqref{eq:Aj-from-gk} into
$a_r=\sum_j A_j(r)q^{jr}$ and then into the definition of $Z_n$.
There are only finitely many pairs $(j,k)$, so exponentiation and
\eqref{eq:fixed-det}, with $u=q^jT$, give the determinant formula.
Every cycle on $\mathcal S_k$ has length dividing $L$. Its determinant
contributes $1-(q^jT)^d$, proving \eqref{eq:zeta-cycle-final} and
\eqref{eq:bjd}. Integrality is explicit.
\end{proof}

The exponents can be computed without constructing the sets
$\mathcal S_k$. Their cycle decomposition and \eqref{eq:Aj-from-gk}
give
\begin{equation}\label{eq:Aj-divisor}
 A_j(r)=\sum_{\substack{d\mid L\\d\mid r}}d b_{j,d}.
\end{equation}
Consequently M\"obius inversion gives
\begin{equation}\label{eq:mobius}
 b_{j,d}=\frac1d\sum_{c\mid d}\mu(d/c)[x^j]F_{\bar c}(x)
       \qquad(d\mid L).
\end{equation}
The theorem proves the divisibility by $d$ in this expression.
Thus it suffices to compute the partition polynomials for the divisors
of $L$. When $L=1$ this reduces to
$Z_n(D,T)=\prod_j(1-q^jT)^{-[x^j]F(x)}$.

If $Z_n=P_Z/Q_Z$ is in lowest terms, cancellation can only decrease
the degrees, so
\[
 \deg Q_Z\le\sum_{j}\sum_{\substack{d\mid L\\b_{j,d}>0}}d b_{j,d},
 \qquad
 \deg P_Z\le\sum_{j}\sum_{\substack{d\mid L\\b_{j,d}<0}}d(-b_{j,d}).
\]
The exponents need not be positive. Section~\ref{sec:line} gives both
cancellation and a numerator that survives in lowest terms.

\section{Examples and the one-operator case}\label{sec:examples}\label{sec:line}
\subsection{Polynomial equations for one matrix}
Let $P(t)=\prod_i p_i(t)^{a_i}$ be monic and nonconstant, with distinct
monic irreducibles $p_i$ of degrees $e_i$, and let $D=V(P)\subset\A^1$.

\begin{corollary}\label{cor:one-operator}
For every commutative $\F_q$-algebra $K$, evaluation at $t$ identifies
\[
 X_{D,n}(K)\simeq\{A\in\Mat_n(K):P(A)=0\}.
\]
Over a field $K$, this is equivalent to $m_A\mid P$, where $m_A$ is
the minimal polynomial. Over $K_r$, if $P=\prod_{b\in B_r}f_b^{a_b}$
and $d_b=\deg f_b$, the count is exactly \eqref{eq:master-count} with
these degrees and multiplicity bounds.
\end{corollary}
\begin{proof}
A unital map $K[t]/(P)\to\Mat_n(K)$ is specified by the image $A$ of
$t$ and exists precisely when $P(A)=0$. Over a field the annihilator
of the $K[t]$-module $K^n$ is $(m_A)$, proving the divisibility statement.
Its primary block of length $v$ at $f_b$ is $K[t]/(f_b^v)$. The primary
classification therefore gives the assertion, which is Hua's formula
\cite[Theorem~3.1]{Hua} for the one-operator problem.
\end{proof}

The algebra of a finite curvilinear scheme is isomorphic to some
$\F_q[t]/(P)$ exactly when, for each $e$, the number of its degree-$e$
support points is at most the number of monic irreducibles of degree
$e$ over $\F_q$. Necessity follows by factoring $P$. Conversely assign
a different irreducible of the required degree to each support point
and take their prescribed powers. Proposition~\ref{prop:local-model}
identifies the resulting algebra. This is a concrete finite-field
instance of the distinction between local and global monogenicity
\cite{ArpinEtAl}.

\subsection{Double points and idempotents}
For $D=\Spec\F_q[t]/(t^2)$ and $n=2$, put $Q=q^r$. The partitions
$(1,1)$ and $(2)$ contribute $1$ and
$|\GL_2(\F_Q)|/(Q(Q-1))=Q^2-1$. Hence
\begin{equation}\label{eq:square-zero-2-count}
 N_{2,r}(D)=Q^2,\qquad Z_2(D,T)=(1-q^2T)^{-1}.
\end{equation}
For two distinct rational points, either all of the module is at one
point, or it has a one-dimensional summand at each. Thus
\begin{equation}\label{eq:idempotent-count}
 N_{2,r}(D)=2+\frac{|\GL_2(\F_Q)|}{(Q-1)^2}
          =Q^2+Q+2.
\end{equation}
This is the equation $A^2=A$; its zeta is
$(1-T)^{-2}(1-qT)^{-1}(1-q^2T)^{-1}$.

\subsection{Four double points on a smooth plane curve}\label{subsec:plane}
Over \(\F_2\), put \(h(v)=(v^2-v)^2\) and consider the affine curve
and the divisor
\[
 C:\ u^2-u= v h(v),\qquad D=V_C(h).
\]
The derivative of \(u^2-u-vh(v)\) with respect to \(u\) is \(1\).
The curve is geometrically integral. Indeed \(v h(v)\) has a pole
of order five at infinity, whereas a pole of \(w^2-w\), for
\(w\in\overline{\F}_2(v)\), has even order. Thus the defining quadratic
is irreducible over \(\overline{\F}_2(v)\). On setting \(h=0\), we get
\[
 R=\F_2[u,v]/(u^2-u,(v^2-v)^2)
   \ \simeq\ \prod_{(a,b)\in\F_2^2}\F_2[t]/(t^2).
\]
In particular \(D=2\sum_{(a,b)\in\F_2^2}[(a,b)]\). Its algebra has
four rational characters. A quotient of \(\F_2[t]\) has at most two,
one for each possible value of \(t\). Thus this divisor cannot be
realized on the affine line over \(\F_2\).

The matrix equations are \(A^2=A\), \((B^2-B)^2=0\), and \(AB=BA\).
For each of the four labels \((a,b)\) the possible simultaneous blocks
are
\[
 (aI_j,\ bI_j+J_j),\qquad j\in\{1,2\}.
\]
 For \(n=2\) the two
classes at any single label have combined size \(Q^2\) by
\eqref{eq:square-zero-2-count}. Each of the six unordered pairs of
labels contributes \(Q(Q+1)\). With \(Q=2^r\) this gives
\begin{equation}\label{eq:four-points}
 a_r=4Q^2+6Q(Q+1)=10Q^2+6Q.
\end{equation}
For example the total over \(\F_2\) is \(52\).

One can also see the common centralizer in dimension three. Take
\(A=0_2\oplus 1\), \(B=J_2\oplus 0\) over \(\F_2\). The partitions are
\((2)\) at \((0,0)\) and \((1)\) at \((1,0)\).
Any automorphism preserves the two eigenspaces of \(A\).
On the plane it is \(I_2\) or \(I_2+J_2\), and on the line it is the
identity. The simultaneous orbit has \(168/2=84\) ordered pairs.

For this example $Z_2(D,T)=(1-4T)^{-10}(1-2T)^{-6}$.

\subsection{A periodic example with cancellation}
\label{subsec:first-nontrivial-example}

Let \(p(t)\in\F_q[t]\)
be irreducible of degree \(2\), and take \(P=p,\,n=2\).

If \(r\) is odd, \(p\) remains irreducible over \(\F_{q^r}\), and \(a_r=q^{2r}-q^r\).
If \(r\) is even, \(p\) splits into two distinct linear factors over
\(\F_{q^r}\), and \(a_r=q^{2r}+q^r+2\).
Thus \(A_2(r)=1\),
while
\[
A_1(r)
=
\begin{cases}
-1,& r\ \text{odd},\\
1,& r\ \text{even},
\end{cases}
\qquad
A_0(r)
=
\begin{cases}
0,& r\ \text{odd},\\
2,& r\ \text{even}.
\end{cases}
\]

Here \(L=2\).
From the divisor expansion
\[
A_j(r)
=
\sum_{\substack{d\mid2\\d\mid r}}
d\,b_{j,d},
\]
we obtain \(b_{2,1}=1\),
\[
b_{1,1}=-1,
\qquad
b_{1,2}=1,
\]
and \(b_{0,2}=1\),
with all the remaining \(b_{j,d}\) equal to zero.

Therefore formula \eqref{eq:zeta-cycle-final} gives
\[
Z(X_{p,2},T)
=
\frac{1-qT}
{(1-q^2T)(1-q^2T^2)(1-T^2)}.
\]
Since \(1-q^2T^2 = (1-qT)(1+qT)\),
the factor \(1-qT\) cancels, and we finally obtain
\[
\boxed{
Z(X_{p,2},T)
=
\frac{1}
{(1-q^2T)(1+qT)(1-T^2)}.
}
\]
\subsection{A genuine numerator for square-zero \texorpdfstring{$3\times 3$}{3x3} matrices}

Let \(P(t)=t^2,\,n=3\).
Put \(Q=q^r\). The admissible partitions of \(3\) with largest
part at most \(2\) are \((1,1,1)\) and \((2,1)\).

The partition \((1,1,1)\) corresponds to the zero matrix and
therefore contributes one point.

For \(\lambda=(2,1)\)
we have
\[
\lambda'=(2,1),
\qquad
S(\lambda)=2^2+1^2=5,
\]
and \(m_1(\lambda)=m_2(\lambda)=1\).
Hence the local automorphism formula gives
\[
|\Aut(M_\lambda)|
=
Q^5(1-Q^{-1})^2
=
Q^3(Q-1)^2.
\]
The corresponding similarity class therefore has size
\[
\frac{|\GL_3(\F_Q)|}
     {Q^3(Q-1)^2}.
\]
Using
\[
|\GL_3(\F_Q)|
=
Q^3(Q-1)(Q^2-1)(Q^3-1),
\]
this becomes
\[
\frac{(Q^2-1)(Q^3-1)}{Q-1}
=
(Q+1)(Q^3-1)
=
Q^4+Q^3-Q-1.
\]
Adding the zero matrix gives \(\#X_{t^2,3}(\F_Q) = Q^4+Q^3-Q\).
Consequently \(a_r=q^{4r}+q^{3r}-q^r\).

It follows directly from the definition of the zeta function that
\[
\begin{aligned}
\log Z(X_{t^2,3},T)
&=
\sum_{r\ge1}
\left(q^{4r}+q^{3r}-q^r\right)\frac{T^r}{r}\\
&=
-\log(1-q^4T)
-\log(1-q^3T) 
+\log(1-qT).
\end{aligned}
\]
Therefore
\[
\boxed{
Z(X_{t^2,3},T)
=
\frac{1-qT}
     {(1-q^3T)(1-q^4T)}.
}
\]

The numerator in lowest terms is \(P_Z(T)=1-qT\).

\section{Reconstruction from one fixed-size zeta function}
\label{sec:fixed-reconstruction}

The direct calculation has produced the rational function in
\eqref{eq:zeta-cycle-final} from the finite scheme and its Frobenius
cycles. We now take that rational function as the datum, for one
specified size \(n\). Its logarithmic derivative gives the point
counts in every extension. We will recover the local multiplicities
by evaluating the associated counting polynomials near \(x=1\).

Keep the finite curvilinear scheme and residue degrees of
\eqref{eq:base-divisor}. We
write \(K_r=\F_{q^r}\), \(N_{n,r}(D)=\#X_{D,n}(K_r)\), and
\(Z_n(D,T)=Z(X_{D,n},T)\), as in the introduction. Thus
\(N_{n,r}(D)\) is the fixed-size counting sequence used in Section~\ref{sec:counting-series-zeta}.

For \(h\ge1\), put \(J=\Jac(R)\) and define the truncation and its
reduced multiplicity layer by
\begin{equation}\label{eq:inverse-divisors}
 D_{\le h}=\Spec(R/J^h),\qquad
 E_h(D)=\coprod_{i:\,a_i\ge h}\Spec\kappa(p_i),\qquad
 s_h(r)=\#E_h(D)(K_r).
\end{equation}
The local length of \(D_{\le h}\) at \(p_i\) is \(\min(a_i,h)\).
When \(D\) is a divisor on a smooth curve, these constructions are
the divisors \(\sum_i\min(a_i,h)[p_i]\) and
\(\sum_{a_i\ge h}[p_i]\), respectively.
Put \(D_{\le0}=\varnothing\), \(N_{n,r}(\varnothing)=0\) for \(n\ge1\),
and \(Z_n(\varnothing,T)=1\). Let \(\eta_{d,h}(D)\) denote the
number of indices \(i\) with \(e_i=d\) and \(a_i\ge h\).
Thus \(\eta_{d,h}-\eta_{d,h+1}\) counts the degree-\(d\) points of
multiplicity exactly \(h\). The integers \(b_{j,d}\) continue to denote
the exponents in the zeta product \eqref{eq:zeta-cycle-final}.

\begin{theorem}[Reconstruction in one matrix size]\label{thm:single}
For any fixed \(n\ge1\) and any two finite curvilinear schemes \(D,D'\) over
\(\F_q\),
\[
 Z_n(D,T)=Z_n(D',T)
 \quad\Longleftrightarrow\quad
 D_{\le n}\simeq D'_{\le n}\ \text{as finite \(\F_q\)-schemes}.
\]
In particular, within the class of finite curvilinear schemes whose
local lengths are at most \(n\), this one zeta function determines
the entire finite scheme up to isomorphism.
\end{theorem}

For instance \(n[p]\) and \((n+1)[p]\) have the same size-\(n\)
zeta function at any rational point \(p\). Conversely, the theorem
asserts that the counts distinguish every difference in the multiset
of residue degrees and multiplicities surviving the truncation. The
isomorphism in the statement concerns the abstract finite scheme.
Different rational points already give isomorphic simple divisors.
The bound in the last assertion applies to both candidates. Without
an a priori bound, a recovered local length equal to \(n\) can come
from any original length at least \(n\). If every recovered local
length is strictly less than \(n\), however, the truncation certifies
the entire scheme even without a previously supplied bound.

\subsection{Orbit polynomials at one}

For a finite curvilinear scheme \(D\), write \(F_{D,n,r}(x)=F_{\bar r}(x)\) for the
counting polynomial of Section~\ref{sec:period} at size \(n\).
Write \(\ell_b\) for the
number of parts of \(\lambda^{(b)}\), counting repeated parts.

\begin{lemma}[Order and first coefficient at \(x=1\)]\label{lem:weight-at-one}
The order of \(C_\Lambda(x)\) at \(1\) is
\begin{equation}\label{eq:order}
 v_1(C_\Lambda)=n-\sum_b\ell_b
 =\sum_b\sum_{j\ {\rm a\ part\ of}\ \lambda^{(b)}}(d_b j-1).
\end{equation}
Its coefficient of \((x-1)^{v_1(C_\Lambda)}\) is
\begin{equation}\label{eq:initial}
 \frac{n!}{\displaystyle\prod_b
       \left(d_b^{\ell_b}\prod_{v\ge1}m_v(\lambda^{(b)})!\right)} .
\end{equation}
Moreover \(\deg F_{D,n,r}\le n(n-1)\), with the zero polynomial
permitted when no type occurs.
\end{lemma}
\begin{proof}
In \eqref{eq:count-CD} each factor \(x^k-1\) starts with \(k(x-1)\),
and \(x^{N(\Lambda)}\) has value one at \(1\).
There are \(n\) numerator factors, with product of initial coefficients
\(n!\). At \(b\) there are \(\ell_b\) denominator factors, contributing
\(d_b^{\ell_b}\prod_v m_v(\lambda^{(b)})!\). The dimension condition
\eqref{eq:count-dimension} gives the second expression in
\eqref{eq:order}. Finally \(S(\lambda)\ge|\lambda|\), since every
column length of a partition is a nonnegative integer. Substitute into
\eqref{eq:count-degree} and sum the orbit polynomials.
\end{proof}

The polynomial attached to a fixed \(r\) can be identified from the
size-\(n\) point counts alone. If \(l\) is a common multiple of the
residue degrees, then for every \(i\ge0\)
\begin{equation}\label{eq:interp}
 F_{D,n,r}(q^{r+il})=N_{n,r+il}(D).
\end{equation}
For two candidate schemes, choose \(l\) common to both of them.
If their size-\(n\) zetas agree, their counts agree by formal
logarithm, and their polynomials in \eqref{eq:interp} agree at
infinitely many distinct points. Thus they are identical. This
argument needs no advance knowledge of the residue degrees to prove
uniqueness. When the rational zeta function is given explicitly,
Corollary~\ref{cor:period} recovers its exact period from its surviving
zeros and poles.

\subsection{Extracting a multiplicity from a Taylor coefficient}
For a polynomial \(G(x)\), write
\([y^i]G(1+y)\) for its \(i\)-th Taylor coefficient at \(1\).
\begin{lemma}\label{lem:taylor}
Fix \(n,r\) and put \(s=s_1(r)\). Then
\begin{align}
 F_{D,n,r}(1)&=s^n, \label{eq:scalarfromn}\\
 [y^{h-1}]\bigl(F_{D,n,r}(1+y)-F_{D_{\le h-1},n,r}(1+y)\bigr)
  &=\frac{n!}{(n-h)!}\,s^{\,n-h}s_h(r)
        \qquad(2\le h\le n). \label{eq:taylor}
\end{align}
All lower coefficients in the difference in \eqref{eq:taylor} vanish.
We take \(s^0=1\), including when \(s=0\).
\end{lemma}
\begin{proof}
From \eqref{eq:order}, an orbit contributes at \(1\) precisely when
every block is simple and has rational support over \(K_r\).
For multiplicities \(m_1,\ldots,m_s\) of these simple blocks with
\(\sum m_i=n\), formula \eqref{eq:initial} gives \(n!/\prod_i m_i!\).
Their sum is \(s^n\), which also counts the maps from an \(n\)-element
set into the rational support.

In the difference in \eqref{eq:taylor}, every remaining orbit has
a block of length at least \(h\). That block contributes at least
\(h-1\) to the sum in \eqref{eq:order}. Equality for the entire orbit
is possible precisely when the block has length \(h\) at a rational
point, and every other block is simple at a rational point. Since
\(h\ge2\), the length-\(h\) block is unique. Choose its support in
\(s_h(r)\) ways. The remaining \(n-h\) simple blocks may use all \(s\)
rational points, including the chosen support. For each tuple of
simple multiplicities with \(\sum m_i=n-h\), the initial coefficient
is \(n!/\prod_i m_i!\), as the additional block has multiplicity one
among the blocks of length \(h\). Summing gives
\(n!s^{n-h}/(n-h)!\) for each choice of support. This proves both
claims about the difference.
\end{proof}

\begin{proof}[Proof of Theorem~\ref{thm:single}]
If the size-\(n\) zetas of \(D,D'\) agree, the corresponding polynomials
agree for every \(r\) by \eqref{eq:interp}. Their values at \(1\)
give the same nonnegative \(n\)-th root \(s_1(r)\).
For each \(h\) we have the degree-recovery identity
\begin{equation}\label{eq:pointsinverse}
 s_h(r)=\sum_{d\mid r}d\,\eta_{d,h},
 \qquad \eta_{d,h}=\frac1d\sum_{r\mid d}\mu(d/r)s_h(r).
\end{equation}
For \(h=1\) this identifies the two reduced supports as abstract
finite schemes. Now suppose the two truncations at \(h-1\) are
isomorphic for some \(2\le h\le n\). They have identical orbit
polynomials by \eqref{eq:master-count} and \eqref{eq:local-factors}. Subtract those
polynomials in \eqref{eq:taylor}. For every \(r\) with \(s_1(r)>0\),
division yields equality of \(s_h(r)\) for the two schemes. When
\(s_1(r)=0\) both \(s_h(r)\) are already zero. Formula
\eqref{eq:pointsinverse} recovers every \(\eta_{d,h}\), and
Proposition~\ref{prop:local-model} gives isomorphic truncations at \(h\). Induction
through \(h=n\) proves the forward implication. For the converse,
every block in size \(n\) has length at most \(n\) over every
extension. Thus \(N_{n,r}(D)=N_{n,r}(D_{\le n})\) for every \(r\),
and the same holds for \(D'\).
\end{proof}

\begin{example}[Reading the square-zero example in reverse]
At the end of Section~\ref{sec:line} we obtained
\[
 Z_3(D,T)=\frac{1-qT}{(1-q^3T)(1-q^4T)}
\]
by counting the matrices satisfying \(A^2=0\). Suppose now that only
this rational function and \(q\) are given. Its logarithmic derivative
gives \(N_{3,r}=q^{4r}+q^{3r}-q^r\) for every \(r\).
By \eqref{eq:interp} the counting polynomial is therefore
\(F(x)=x^4+x^3-x\) in every splitting class. Since \(F(1)=1\),
formula \eqref{eq:scalarfromn} gives \(s_1(r)=1\) for all \(r\).
Hence the reduced divisor consists of one rational point \(p\).
Its size-three counting polynomial is \(1\), as every generator
acts by a prescribed scalar. For \(h=2\) we obtain
\[
 [y]\big(F(1+y)-1\big)=4+3-1=6=3\cdot2\,s_2(r).
\]
Thus \(s_2(r)=1\) for every \(r\). The length-two truncation is
\(2[p]\), whose polynomial is \(F\) by the calculation in
Section~\ref{sec:line}. The difference in \eqref{eq:taylor} for
\(h=3\) is now zero, so \(s_3(r)=0\) for every \(r\).
The given zeta function recovers \(\F_q[t]/(t^2)\) up to isomorphism.
\end{example}

\begin{corollary}[Finite observations in one size]\label{cor:fixedfinite}
Suppose all residue degrees are at most \(b\). Set
\(l=\lcmop(1,\ldots,b)\) and \(J=n(n-1)\).
The counts \(N_{n,r+il}\) for \(1\le r\le b\) and \(0\le i\le J\)
determine \(D_{\le n}\) up to \(\F_q\)-isomorphism.
\end{corollary}
\begin{proof}
The \(J+1\) distinct arguments in \eqref{eq:interp} determine
\(F_{D,n,r}\) by interpolation for \(1\le r\le b\).
For \(d\le b\) the second formula in \eqref{eq:pointsinverse}
uses only divisors \(r\le b\). Applying \eqref{eq:scalarfromn} and
then \eqref{eq:taylor} in order of increasing \(h\) reconstructs all
entries. The degree bound accounts for the rest.
\end{proof}

For example, in size two let \(u\) be the number of support points
of relative degree two over \(K_r\). The four possible module types
give
\[
 F_{D,2,r}(x)=s_1(r)+s_2(r)(x^2-1)+\binom{s_1(r)}2 x(x+1)+u\,x(x-1).
\]
In this size the reconstruction also has the short form
\(s_1(r)=\sqrt{F_{D,2,r}(1)}\) and \(s_2(r)=s_1(r)-F_{D,2,r}(0)\).
Here the square root is the nonnegative one.

\subsection{The zeta quotient at the first possible size}
Let \(Z(Y,T)\) denote the Hasse--Weil zeta function of \(Y/\F_q\).
For a size-\(m\) cyclic block at a rational point put
\begin{equation}\label{eq:inv-cyclic-orbit}
 L_m(x)=x^{(m-1)(m-2)/2}\prod_{i=2}^m(x^i-1)
       =\sum_j c_{m,j}x^j,\qquad L_1=1 .
\end{equation}
\begin{proposition}\label{thm:layer}
For every \(m,r\ge1\),
\begin{align}
 N_{m,r}(D)-N_{m,r}(D_{\le m-1})
   &=L_m(q^r)\,s_m(r), \label{eq:layer}\\
 \frac{Z_m(D,T)}{Z_m(D_{\le m-1},T)}
   &=\prod_{j=0}^{m(m-1)} Z(E_m(D),q^jT)^{c_{m,j}} . \label{eq:relative}
\end{align}
\end{proposition}
\begin{proof}
In size \(m\) a block of length at least \(m\) exhausts the entire
space. Its support is rational over \(K_r\) and its length is exactly
\(m\). Put \(Q=q^r\) and \(G_m(Q)=|\GL_m(K_r)|\), as in \eqref{eq:Gn-definition}. Each of the \(s_m(r)\) possible supports gives one orbit, of
size \(G_m(Q)/(Q^{m-1}(Q-1))=L_m(Q)\). These are exactly the
orbits lost in passing to \(D_{\le m-1}\). For the zeta quotient,
multiply \eqref{eq:layer} by \(T^r/r\), sum over \(r\) and exponentiate
using \eqref{eq:inv-cyclic-orbit}.
\end{proof}

\subsection{The exact period after cancellations}
Equation \eqref{eq:zeta-cycle-final} bounds the orders of the roots
of unity occurring in the factors. The identity \eqref{eq:scalarfromn}
also shows what the reduced rational function remembers about that bound.
\begin{corollary}[Exact period after cancellation]\label{cor:period}
Write \(Z_n(D,T)=\prod_\alpha(1-\alpha T)^{-m_\alpha}\) over
\(\mathbb C\) in lowest terms, so the signed integers \(m_\alpha\)
are nonzero. Each \(\alpha\) has a unique expression
\(\alpha=q^j\zeta_\alpha\) with \(j\) a nonnegative integer and
\(\zeta_\alpha\) a root of unity. The least common multiple of the
orders of the \(\zeta_\alpha\) is precisely \(\lcmop_i e_i\).
This is also the least period of the sequence of counting polynomials
\(r\mapsto F_{D,n,r}(x)\).
\end{corollary}
\begin{proof}
The finite product in \eqref{eq:zeta-cycle-final} shows that the
least common multiple \(e\) of the orders divides \(L=\lcmop_i e_i\).
The absolute value of \(\alpha\) specifies \(j\) uniquely.
Logarithmic differentiation gives \(N_{n,r}=\sum_\alpha m_\alpha\alpha^r\).
On each progression modulo \(L\), polynomial uniqueness in
\eqref{eq:interp} shows that
\begin{equation}\label{eq:spectral}
 F_{D,n,r}(x)=
 \sum_j x^j\sum_{|\alpha|=q^j}m_\alpha\zeta_\alpha^r .
\end{equation}
Thus \(e\) is a period. For any period \(k\), take a common multiple
\(v\) of \(k\) and \(L\). Equation \eqref{eq:scalarfromn} gives
\(s_1(k)^n=F_{D,n,k}(1)=F_{D,n,v}(1)=s_1(v)^n\).
Every geometric support point is rational over \(K_v\), so equality
of the two counts implies that all of them are rational over \(K_k\).
Consequently every \(e_i\) divides \(k\). Applying this to \(k=e\)
proves \(e=L\) and also proves minimality of the period. For empty
support the empty least common multiple is one.
\end{proof}

In particular, a rational function \(Z_n(D,T)\) given explicitly supplies
the counting polynomials by \eqref{eq:spectral} even when no bound on
the residue degrees is supplied. Computing them for the positive divisors \(r\)
of the recovered period \(L\) suffices in \eqref{eq:pointsinverse}.

\section{Reconstruction from a finite table}\label{sec:inversion}

Fix a positive integer \(B\), and now allow both the size \(n\) and
extension degree \(r\) to vary subject to \(nr\le B\). In terms of the
data of Section~\ref{sec:fixed-reconstruction}, the answer is again
exact.
\begin{theorem}[Finite reconstruction]\label{thm:inverse}
Let \(D,D'\) be finite curvilinear schemes over the
same finite field, and let \(B\ge1\). The following conditions are
equivalent.
\begin{enumerate}
\item[\textup{(i)}] \(N_{n,r}(D)=N_{n,r}(D')\) for all positive \(n,r\) with \(nr\le B\).
\item[\textup{(ii)}] \(\eta_{d,j}(D)=\eta_{d,j}(D')\) for all positive \(d,j\) with \(dj\le B\).
\end{enumerate}
The integers in \textup{(ii)} can be recovered from the counts
in \textup{(i)} by the explicit inversion \eqref{eq:inverse}.
\end{theorem}

If the \(\F_q\)-dimension \(e_i a_i\) of every local factor of both
schemes is bounded by \(B\), this table therefore determines whether
their coordinate algebras are isomorphic over \(\F_q\). An upper bound
\(B\) on their total degrees suffices.

As in the normalized count \eqref{eq:formal-identity-direct}, put
\(h_{n,r}(D)=N_{n,r}(D)/G_n(q^r)\). A single length-\(j\) block
over \(\F_{q^d}\) has automorphism order
\begin{equation}\label{eq:cyclic}
 U_{d,j}=q^{d(j-1)}(q^d-1),
\end{equation}
the number of units in \(\F_{q^d}[t]/(t^j)\).

For \(w\ge1\), put \(A_i=\mathcal O_{D,p_i}\), with maximal ideal
\(\mathfrak m_i\), and define the finite subscheme
\begin{equation}\label{eq:trunc}
 \begin{split}
 \nu_i(w)&=\min\!\left(a_i,\left\lfloor\frac{w-1}{e_i}\right\rfloor\right),\\
 D_{<w}&=\coprod_{i:\,\nu_i(w)>0}\Spec(A_i/\mathfrak m_i^{\nu_i(w)}).
 \end{split}
\end{equation}
For a divisor on a smooth curve this is the subdivisor
\(\sum_i\nu_i(w)[p_i]\). Terms with zero local length are omitted. In particular
\(D_{<1}=\varnothing\). The structure of \(D_{<w}\) as a finite
scheme is already specified by the entries \(\eta_{d,j}\) with \(dj<w\).
For each \(d<w\), put \(m=\lfloor(w-1)/d\rfloor\). Its degree-\(d\)
points of multiplicity \(j<m\) occur \(\eta_{d,j}-\eta_{d,j+1}\) times,
and those of multiplicity \(m\) occur \(\eta_{d,m}\) times.

\begin{lemma}[A block at the first possible value of \(nr\)]
\label{lem:boundary}
If a representation in size \(n\) over \(K_r\) contains a block of
length \(j\) above a point of original degree \(d\), then \(dj\le nr\).
If \(dj=nr\), then \(r\mid d\), and the representation consists of
that single block. Consequently \(h_{n,r}(D)=h_{n,r}(D_{<w})\)
whenever \(nr<w\). For \(nr=w\) one has
\begin{equation}\label{eq:boundary}
 \frac{h_{w/r,r}(D)-h_{w/r,r}(D_{<w})}{r}
   =\sum_{r\mid d\mid w}\frac{\eta_{d,w/d}(D)}{U_{d,w/d}}.
\end{equation}
\end{lemma}
\begin{proof}
Set \(g=\gcd(d,r)\). By \eqref{eq:local-factors}, the block occupies \(jd/g\)
dimensions over \(K_r\). Thus \(jd\le ng\le nr\). Equality throughout
gives \(g=r\) and \(jd/g=n\), leaving no room for another block. If
\(nr<w\), all blocks satisfy \(jd<w\) and are present in \(D_{<w}\).

Now let \(nr=w\). Precomposition with the quotient onto the algebra
of \(D_{<w}\) identifies its representations with those of \(D\)
whose local blocks obey the smaller length bounds. Any remaining
representation contains a block with \(jd\ge w\). The inequality just
proved forces \(jd=w\). Precisely \(\eta_{d,w/d}\) ground-field points
admit this block. Each splits into \(r\) closed points over \(K_r\),
with common residue cardinality \(Q^{d/r}=q^d\). The \(r\) choices
of support give distinct isomorphism classes, each with automorphism
order \(U_{d,w/d}\) by \eqref{eq:cyclic}. Each class contributes the
reciprocal of this order to \(h_{w/r,r}\). Summing and dividing by
\(r\) proves the formula.
\end{proof}

\begin{proof}[Proof of Theorem~\ref{thm:inverse}]
If the profile \(\eta_{d,j}\) is known for \(dj\le B\), it determines the
algebra of \(D_{<B+1}\). Lemma~\ref{lem:boundary} and
\eqref{eq:master-count} give all counts with \(nr\le B\).

Conversely, increase \(w\) from \(1\) through \(B\). Assume that the
entries with \(dj<w\) have been recovered. They give the algebra of
\(D_{<w}\), so \eqref{eq:master-count} computes
\(h_{w/r,r}(D_{<w})\) for every \(r\mid w\). Define
\[
 Y_w(r)=\frac{h_{w/r,r}(D)-h_{w/r,r}(D_{<w})}{r}
 \qquad(r\mid w).
\]
The left side of \eqref{eq:boundary} is now known. M\"obius inversion
on the divisors of \(w\) gives
\begin{equation}\label{eq:inverse}
 \boxed{\displaystyle
 \eta_{d,w/d}(D)=U_{d,w/d}\sum_{d\mid r\mid w}\mu(r/d)\,Y_w(r)
 \qquad (d\mid w).}
\end{equation}
Indeed, on substituting the right side of \eqref{eq:boundary}, a
term with index \(e\) receives the factor
\(\sum_{d\mid r\mid e}\mu(r/d)\), which is one for \(e=d\) and zero
otherwise. At \(w=1\) the background scheme is empty. Induction
therefore finds every required entry.
\end{proof}

\begin{corollary}[Equations in one operator]\label{cor:affine}
Let \(f,g\in\F_q[t]\) be nonconstant monic polynomials of degrees
at most \(B\). If
\[
 \#\{A\in\Mat_n(K_r):f(A)=0\}
 =
 \#\{A\in\Mat_n(K_r):g(A)=0\}
 \qquad(nr\le B),
\]
then the multisets of pairs consisting of the degree and multiplicity
of each distinct irreducible factor of \(f\) and \(g\) agree.
Conversely, equality of these multisets gives equal counts for every
\(n,r\).
\end{corollary}
\begin{proof}
Take the zero divisors of \(f\) and \(g\) on the affine line. The
largest product \(dj\) occurring for either polynomial is bounded
by its degree. Apply Theorem~\ref{thm:inverse}, then take successive
differences in \(j\), extending the profile by zero beyond the bound.
The converse follows from Proposition~\ref{prop:local-model}. This gives an inverse to the fixed-field counting problem of Hodges \cite{Hodges} and Hua \cite{Hua} when the permitted finite extensions are included. More generally,
Theorem~\ref{thm:single} shows that the zeta function for one fixed
size \(n\) recovers all pairs \((\deg P,\min(n,\operatorname{ord}_P f))\)
as \(P\) runs through the distinct irreducible factors. In particular,
size \(B\) suffices under the degree bound of this corollary.
\end{proof}

\subsection{Which tables occur?}
Given a proposed table of numbers \(N_{n,r}\) with \(nr\le B\),
divide by \(G_n(q^r)\) and run \eqref{eq:inverse} in order of increasing
\(w\). If the procedure fails the following test, stop at the first
failure.
\begin{corollary}[Realizability]\label{cor:image}
A table is realized by a finite effective divisor on some smooth
projective geometrically integral curve over \(\F_q\) if and only if
the entries recovered at each step are nonnegative integers, and for
each \(d\) they are weakly decreasing in \(j\) throughout
\(1\le j\le\lfloor B/d\rfloor\).
\end{corollary}
\begin{proof}
Necessity follows from the definition of \(\eta_{d,j}\).
For sufficiency, append a zero to every recovered degree-\(d\)
list. Successive differences give the desired numbers of points of
each multiplicity. Choose distinct closed points of the indicated
degrees in a sufficiently large affine space by assigning a distinct
rational vector as a tag for each point in the first coordinates,
and using a root of an irreducible polynomial of the specified degree
in the last coordinate. All Frobenius conjugates have the same tag.
In the ambient projective space, Poonen's Bertini theorem
\cite[Corollary~3.4]{Poonen} gives a smooth projective geometrically
integral curve through this finite set. Assign the prescribed
multiplicities on that curve. At every \(w\), formula
\eqref{eq:boundary} inverts \eqref{eq:inverse}. Induction shows that
the constructed divisor realizes precisely the given table. If all
lists vanish, take the empty divisor.
\end{proof}

\subsection{Sharpness at the boundary}
For a degree-\(d\) point \(P\), the counts for \(j[P]\) and
\((j-1)[P]\) agree whenever \(nr<dj\). At \(nr=dj\), the difference
is positive exactly for \(r\mid d\), and then equals
\(rG_{dj/r}(q^r)/U_{d,j}\). Even under a bound \(B\) on the total
degree, the threshold \(B\) in Theorem~\ref{thm:inverse} cannot be
replaced by \(B-1\), as seen by taking \(B[P]\) and \((B-1)[P]\) at a rational
point. A separate, stronger assertion concerns individual observations
when arbitrary numbers of points are allowed.

\begin{proposition}\label{prop:indispensable}
Fix \(w\ge1\) and \(r_0\mid w\). There are two divisors on the same
smooth projective geometrically integral curve for which every count
with \(nr\le w\) agrees except the count at
\((n,r)=(w/r_0,r_0)\).
\end{proposition}
\begin{proof}
For each \(d\mid r_0\), let \(j=w/d\) and
\(x_d=U_{d,j}\mu(r_0/d)\). Choose \(|x_d|\) different points of
degree \(d\), on one curve as in Corollary~\ref{cor:image}.
When \(x_d>0\), give these points multiplicities \(j\) in \(D^+\)
and \(j-1\) in \(D^-\). For \(x_d<0\), interchange the two
assignments. A multiplicity of zero omits the point.
The two truncations at \(<w\) are equal. For \(r\mid w\), subtract
\eqref{eq:boundary} for the two divisors. The result is
\[
 \frac{h_{w/r,r}(D^+)-h_{w/r,r}(D^-)}{r}
   =\sum_{r\mid d\mid r_0}\mu(r_0/d)
   =\one_{r=r_0}.
\]
When \(r\nmid r_0\) the sum is empty. Multiplication by
\(rG_{w/r}(q^r)\) gives the claimed difference in raw counts.
\end{proof}

\section{Distinguishing divisors on projective curves}\label{sec:inverse-examples}

We illustrate both inversions with closed points on projective curves.
The first family also shows why the matrix size in
Theorem~\ref{thm:single} matters even in a single linear system.

\subsection{Linear equivalence and an arbitrarily late first difference}

On the elliptic curve \(E/\F_5\) with affine equation \(y^2=x^3-x\),
let \(O\) be the point at infinity and \(P=(0,0)\). For each \(m\ge2\)
consider the two divisors
\begin{equation}\label{eq:ellfamily}
 D_m=(m+2)[P]+(m-1)[O],\qquad
 D'_m=m[P]+(m+1)[O].
\end{equation}
\begin{proposition}\label{prop:ellfamily}
The divisors in \eqref{eq:ellfamily} are linearly equivalent, have the
same reduced support, and have degree \(2m+1\). Their representation
zeta functions agree for every size \(n<m\). In size \(m\) their
point counts differ over every extension, by precisely
\[
 N_{m,r}(D'_m)-N_{m,r}(D_m)=L_m(5^r).
\]
\end{proposition}
\begin{proof}
The polynomial \(x^3-x\) has distinct roots in \(\F_5\), so the
projective Weierstrass cubic is smooth. The function \(x\) vanishes
only at \(P\). There \(y\) is a parameter and \(y^2=x(x^2-1)\) with
\(x^2-1\) a unit, so the order of vanishing is two. Its only pole is
at \(O\), also of order two by the degree of a principal divisor.
Thus \(D_m-D'_m=2[P]-2[O]=\operatorname{div}(x)\).
Both multiplicities in each divisor are at least \(m-1\), and their
truncations at \(m-1\) coincide. The reduced set of points of
multiplicity at least \(m\) consists of \(P\) for \(D_m\) and of
\(P,O\) for \(D'_m\). Both points are rational over \(\F_5\).
Now apply Proposition~\ref{thm:layer}.
\end{proof}

For \(m=2\), let \(Q=5^r\). With two rational labels there are two
scalar classes, one mixed orbit of size \(Q(Q+1)\), and an orbit of
size \(Q^2-1\) at each point admitting a length-two block. It follows
that the counts for \(D_2\) and \(D'_2\) are \(2Q^2+Q+1\) and
\(3Q^2+Q\), respectively. Their size-two zeta quotient is
\[
 \frac{Z_2(D'_2,T)}{Z_2(D_2,T)}=\frac{1-T}{1-25T}.
\]
For every \(m\) the construction takes place in one linear system on
the same elliptic curve, with both divisors supported at the same two
points.

\subsection{Minimum degree on two prescribed closed points}

For one divisor the representation scheme depends only on its
coordinate algebra. To measure how the linear system on a given
curve affects the count, fix two distinct closed points \(P,Q\) on
a smooth projective geometrically integral curve \(C/\F_q\). Write
\(\mathrm{Cl}^0(C)\) for the group of degree-zero divisors, written
in closed points, modulo principal divisors of functions in
\(\F_q(C)^\times\). Put \(e=\deg P\), \(f=\deg Q\), \(g=\gcd(e,f)\),
and let \(h\) be the order in \(\mathrm{Cl}^0(C)\) of the class of
\[
 B_0=\frac{f}{g}[P]-\frac{e}{g}[Q].
\]
The zero class has order one. For \(m\ge2\) let \(\delta_m(P,Q)\)
be the minimum common degree of two linearly equivalent effective
divisors \(A,A'\) on \(C\) with support exactly \(\{P,Q\}\) such
that \(Z_j(A,T)=Z_j(A',T)\) for every \(1\le j<m\), and
\(Z_m(A,T)\ne Z_m(A',T)\).

\begin{theorem}[Minimum degree for the first distinguishing size]
\label{thm:two-point-degree}
Such pairs exist for every \(m\ge2\), and
\begin{equation}\label{eq:two-point-degree}
 \boxed{\displaystyle
 \delta_m(P,Q)=(m-1)(e+f)+h\,\lcmop(e,f)
 +\begin{cases}e,& e=f,\\[1pt]0,& e\ne f.\end{cases}}
\end{equation}
In particular, at two rational points
\(\delta_m(P,Q)=2m-1+h\), where \(h=\operatorname{ord}([P-Q])\).
\end{theorem}
\begin{proof}
We first justify that \(h\) is finite over the stated field. Choose a
multiple \(H\) of \(P\) of degree at least the genus of \(C\).
Riemann--Roch gives a nonzero section over \(\F_q\) of
\(\mathcal O_C(H+iB_0)\) for every \(i\ge0\). There are only finitely
many effective \(\F_q\)-divisors of degree \(\deg H\), since there
are finitely many closed points of each bounded degree. Two of the
classes \([H+iB_0]\) must therefore coincide. Every degree-zero
divisor on the given pair is an integral multiple of \(B_0\).
Consequently the principal divisors on the pair are generated by
\[
 \alpha[P]-\beta[Q]=hB_0,\qquad
 \alpha=hf/g,\quad\beta=he/g,\quad
 e\alpha=f\beta=h\,\lcmop(e,f).
\]

Put \(t=m-1\). For any pair \(A,A'\) in the definition of
\(\delta_m\), Theorem~\ref{thm:single} gives isomorphic truncations at
\(t\) and nonisomorphic truncations at \(m\). We claim that all four
multiplicities are at least \(t\). If \(e\ne f\), the residue degree
identifies each point in either truncation. A multiplicity below
\(t\) would thus have the same value at that point in \(A\) and \(A'\).
Equality of total degrees would force the other multiplicities to
coincide as well. If \(e=f\), a value below \(t\) would occur in
both unordered pairs of original multiplicities. The sums of the
two pairs agree, so the other entries would also agree as an
unordered pair. In either case the size-\(m\) zetas would agree,
contrary to hypothesis.

After interchanging \(A\) and \(A'\) if necessary, their multiplicities
at \((P,Q)\) can now be written
\[
 (t+u+k\alpha,\ t+v),\qquad (t+u,\ t+v+k\beta),
 \qquad u,v\ge0,\quad k\ge1.
\]
Indeed, the difference is a nonzero principal divisor on the pair.
The common degree is
\[
 t(e+f)+eu+fv+kh\,\lcmop(e,f).
\]
If \(e\ne f\), choose \(u=v=0\) and \(k=1\). The truncations at
\(t\) agree pointwise. In the size-\(m\) truncations the multiplicity
\(m\) lies at a point of degree \(e\) in one divisor and at a point
of degree \(f\) in the other. Theorem~\ref{thm:single} distinguishes
these zetas, giving the minimum.

If \(e=f\), then \(\alpha=\beta=h\). At \(u=v=0\) the two full
divisors have the same unordered multiplicities and hence isomorphic
coordinate algebras for every \(k\). Thus \(u+v\ge1\) is necessary.
The choice \(u=1,v=0,k=1\) attains the additional degree \(e\).
Both truncations at \(t\) agree pointwise. At level \(m\) one
divisor has one point of multiplicity at least \(m\), while the other
has two. This proves \eqref{eq:two-point-degree}.
\end{proof}

At rational points the classical period \(h\) is the least positive
integer for which \(h(P-Q)\) is principal, as in the theory of
two-point Weierstrass semigroups \cite{LandiVicino}. Formula
\eqref{eq:two-point-degree} recovers \(h\) from the minimum degree
in these two-point linear systems together with the first
distinguishing matrix size. On \(\mathbb P^1\) the period of a
rational pair is one, and the minimum is \(2m\). For \(P,O\) in
\eqref{eq:ellfamily} the period is two. Indeed the function \(x\) gives
\(2(P-O)\), and a principal divisor \(P-O\) would give a
degree-one map from the elliptic curve to \(\mathbb P^1\).
Thus the degree \(2m+1\) in Proposition~\ref{prop:ellfamily}
is optimal for that pair.

\subsection{A quadratic point and the boundary \texorpdfstring{\(nr=4\)}{nr = 4}}

On the smooth projective elliptic curve \(y^2=x^3+x+1\) over
\(\F_5\), the affine fiber \(x=1\) is a single point \(P\) of degree
two, since \(3\) is a nonsquare. The Weierstrass discriminant is
nonzero because \(4+27\not\equiv0\bmod5\). With \(O\) the point
at infinity, \(\operatorname{div}(x-1)=[P]-2[O]\), since the fiber is
reduced and the pole at \(O\) has order two. Thus \(h=1\) for this
pair of degrees \(1,2\), and \eqref{eq:two-point-degree} gives
\(\delta_m(O,P)=3m-1\).

Now take \(D=2[P]\). Its truncation \(D_{<4}\) is \([P]\), the reduced quadratic
case of Section~\ref{subsec:first-nontrivial-example}. At weight four,
\(U_{2,2}=25(25-1)=600\). The normalized differences are
\[
\begin{array}{c@{\qquad}c@{\qquad}c@{\qquad}c}
\toprule
(n,r)& h_{n,r}(2[P])-h_{n,r}([P])&Y_4(r)&
 \text{new classes}\\
\midrule
(4,1)&1/600&1/600&1\\
(2,2)&2/600&1/600&2\\
(1,4)&0&0&0\\
\bottomrule
\end{array}
\]
For example, in size two over \(\F_{25}\), the reduced fiber splits
into two rational points. Its count is \(2+25(26)=652\).
Each point acquires one orbit of size \(25^2-1=624\) in the double
fiber, giving \(1900\). In \eqref{eq:inverse}, the equal first two
values of \(Y_4\) give
\(\eta_{1,4}=U_{1,4}(Y_4(1)-Y_4(2))=0\).
Also \(\eta_{2,2}=600(Y_4(2)-Y_4(4))=1\) and \(\eta_{4,1}=0\).
The calculation assigns the extra block to its original residue degree
even though it splits after base change.

\subsection{Reading a multiplicity from the four-point example}
Return to the four double rational points of
Section~\ref{subsec:plane}, on the smooth projective model of the same
curve. Equation~\eqref{eq:four-points} gives \(N_{2,r}(D)=10Q^2+6Q\)
with \(Q=2^r\). For the reduced support, the four scalar classes and
six mixed orbits instead give \(N_{2,r}(D_{\rm red})=4+6Q(Q+1)\).
At \(Q=2\) the counts are \(52\) and \(40\). Their difference, divided
by \(L_2(2)=3\) in \eqref{eq:layer}, recovers four points of
multiplicity at least two. One can read the same conclusion directly
from \(F(x)=10x^2+6x\), using \(s_1(r)=\sqrt{F(1)}=4\) and
\(s_2(r)=s_1(r)-F(0)=4\). This applies to a divisor whose algebra
already required two generators over the ground field.

\subsection{An elliptic divisor containing the point at infinity}
\label{subsec:five-points}
Let \(E/\F_2\) be the projective cubic
\(Y^2Z+YZ^2=X^3+XZ^2\). On \(Z=1\) its partial derivative with
respect to \(y\) is one. Its unique point at infinity is
\(O=[0:1:0]\), where the derivative with respect to \(Z\) is one.
Thus \(E\) is a smooth plane cubic with a rational point. For
\(x=0,1\), both \(y=0,1\) solve its equation, so
\(E(\F_2)\) consists of these four points and \(O\). Set
\[
                       D=2\sum_{P\in E(\F_2)}[P].
\]
Any embedding of \(D\) in \(\PP^1_{\F_2}\) would embed its five
distinct rational points, whereas \(\#\PP^1(\F_2)=3\). In particular
its coordinate algebra has no single generator over \(\F_2\).

Write \(Q=2^r\). In size two each of the five labels admits a scalar
orbit and a length-two orbit of size \(Q^2-1\). Each of the ten pairs
of distinct labels contributes a mixed orbit of size \(Q(Q+1)\).
All five labels are rational over every extension. Hence
\[
 N_{2,r}(D)=5+5(Q^2-1)+10Q(Q+1)=15Q^2+10Q,
 \qquad
 Z_2(D,T)=\frac{1}{(1-4T)^{15}(1-2T)^{10}}.
\]

\section{Partial reconstruction beyond the curvilinear case}
\label{sec:singular-intersections}

The partition classification does not extend to local algebras with
more than one tangent direction. We retain two precise conclusions:
matrix size two detects the embedding dimension, and a Gorenstein socle
first becomes visible at the full algebra length. A single family of
singular-curve intersections shows that the reconstruction theorem
cannot be extended to arbitrary finite schemes.

Throughout this section, \(A\) is a finite-dimensional commutative
local \(\F_q\)-algebra with maximal ideal \(\m\) and residue field
\(A/\m=\F_q\). We use
\[
 A_r=A\otimes_{\F_q}K_r,\qquad K_r=\F_{q^r},\qquad Q=q^r,
\]
and extend the previous notation by
\[
 N_{n,r}(A)=\#\Hom_{K_r\text{-alg}}(A_r,\Mat_n(K_r)),
 \qquad
 Z_n(A,T)=\exp\!\left(\sum_{r\ge1}N_{n,r}(A)\frac{T^r}{r}\right).
\]
These are the counts and zeta functions of \(\Spec A\); all maps are
unital, and a basis of the representation space is specified. The
rational-residue-field hypothesis is part of the statements below.
\subsection{Embedding dimension from size two}

\begin{proposition}[Embedding dimension from a matrix zeta function]
\label{prop:sing-size-two}
Set \(e=\dim_{\F_q}\m/\m^2\). For every \(r\ge1\),
\begin{equation}\label{eq:sing-size-two-count}
 N_{2,r}(A)=1+(Q+1)(Q^e-1)=Q^{e+1}+Q^e-Q.
\end{equation}
Consequently,
\begin{equation}\label{eq:sing-size-two-zeta}
 Z_2(A,T)=\frac{1-qT}{(1-q^eT)(1-q^{e+1}T)}.
\end{equation}
In particular, \(Z_2(A,T)\) determines the embedding dimension.
The formulas include \(e=0\), when \(A=\F_q\).
\end{proposition}
\begin{proof}
The algebra \(A_r\) is local, with nilpotent maximal ideal
\(\m_r=\m\otimes K_r\) and residue field \(K_r\). Hence every
element of \(\m_r\) acts nilpotently in a representation. If all of
\(\m_r\) acts by zero, there is exactly one representation, namely
the scalar action through the residue field.

Otherwise choose a nonzero matrix \(N\) in the image of \(\m_r\).
It is a nonzero nilpotent matrix of size two, so \(N^2=0\). Its
centralizer in \(\Mat_2(K_r)\) is \(K_r I_2+K_r N\), whose
nilpotent elements are precisely the multiples of \(N\).
Commutativity therefore implies that the entire image of \(\m_r\)
lies in \(K_rN\), and the representation kills \(\m_r^2\).
It is determined by a nonzero linear map
\[
 \lambda:\m_r/\m_r^2\longrightarrow K_r,
 \qquad a\longmapsto\lambda(a)N.
\]
Conversely, every such map and every nonzero nilpotent \(N\) define
a representation, because products of elements of \(\m_r\) map to
zero. There are \(Q^e-1\) choices of \(\lambda\).

All nonzero nilpotent matrices of size two form one conjugacy class.
Their centralizer in \(\GL_2(K_r)\) has order \(Q(Q-1)\), so
there are \(Q^2-1\) such matrices. The pairs
\((\lambda,N)\) and \((c\lambda,c^{-1}N)\), \(c\in K_r^\times\),
define the same representation, and these are exactly the repetitions.
Thus the nontrivial representations number
\((Q^e-1)(Q^2-1)/(Q-1)\). Adding the scalar representation proves
\eqref{eq:sing-size-two-count}. Taking the formal exponential gives
\eqref{eq:sing-size-two-zeta}. Finally \(e\) is uniquely determined
already by \(N_{2,1}(A)\), since \(q^e\) is recovered from the first
expression in \eqref{eq:sing-size-two-count}.
\end{proof}

\subsection{An exact visibility threshold for a Gorenstein socle}

Let
\[
 \operatorname{Soc}(A)=(0:_A\m)
\]
be the socle. An Artinian local algebra with residue field \(\F_q\)
is Gorenstein precisely when its socle is one-dimensional over
\(\F_q\). We use the standard essential-socle argument underlying
the faithful-module bound in Bergman~\cite[Lemma~10]{BergmanCommuting}.
The counting statement below also identifies the complete first
nonzero difference.

\begin{theorem}[First detection of a Gorenstein socle]
\label{thm:socle-visibility}
Suppose that \(A\) is Gorenstein, that
\(\ell=\dim_{\F_q}A\ge2\), and put
\(B=A/\operatorname{Soc}(A)\). Then, for every \(r\ge1\),
\begin{equation}\label{eq:socle-invisible}
 N_{n,r}(A)=N_{n,r}(B)\qquad(1\le n<\ell).
\end{equation}
At the first possible size one has
\begin{equation}\label{eq:socle-first-count}
 N_{\ell,r}(A)-N_{\ell,r}(B)
 =\frac{|\GL_\ell(K_r)|}{Q^{\ell-1}(Q-1)}
 =L_\ell(Q),
\end{equation}
where \(L_\ell\) is the polynomial in
\eqref{eq:inv-cyclic-orbit}. In particular the zeta functions agree
for every \(n<\ell\), whereas
\begin{equation}\label{eq:socle-first-zeta}
 \frac{Z_\ell(A,T)}{Z_\ell(B,T)}
 =\prod_{j=0}^{\ell(\ell-1)}(1-q^jT)^{-c_{\ell,j}}\ne1.
\end{equation}
\end{theorem}
\begin{proof}
Write \(S=\operatorname{Soc}(A)\). First note that every nonzero
ideal \(J\) of \(A\) contains \(S\). Indeed, choose the largest
\(v\) such that \(\m^vJ\ne0\). Then
\(0\ne\m^vJ\subseteq S\cap J\), and the one-dimensionality of
\(S\) gives \(S\subseteq J\).

This argument applies over every \(K_r\). More explicitly, \(A_r\)
is local with residue field \(K_r\); tensoring the kernel of the
multiplication maps by generators of \(\m\) shows that
\(\operatorname{Soc}(A_r)=S\otimes K_r\). Thus \(A_r\) again has
one-dimensional socle. Fix a generator \(s\) of this socle.

A representation \(\rho:A_r\to\End_{K_r}(V)\) factors through
\(B_r\) exactly when \(\rho(s)=0\). If \(\rho(s)\ne0\), choose
\(v\in V\) with \(\rho(s)v\ne0\), and consider the module map
\[
 \varphi:A_r\longrightarrow V,\qquad a\longmapsto\rho(a)v.
\]
Its kernel is an ideal. If it were nonzero, it would contain the
socle, contradicting \(\varphi(s)\ne0\). Hence \(\varphi\) is
injective and \(\dim_{K_r}V\ge\ell\). This proves
\eqref{eq:socle-invisible}, since precomposition with
\(A_r\twoheadrightarrow B_r\) identifies the representations of
\(B_r\) with those of \(A_r\) annihilating its socle.

When \(\dim_{K_r}V=\ell\), the injective map \(\varphi\) is an
isomorphism. Therefore every representation not factoring through
\(B_r\) is isomorphic to the regular module \(A_r\), and conversely
the regular module does not annihilate \(s\). These representations
constitute a single \(\GL_\ell(K_r)\)-orbit. Its stabilizer is
\(\Aut_{A_r}(A_r)=A_r^\times\). Since the maximal ideal of \(A_r\)
has \(Q^{\ell-1}\) elements,
\[
 |A_r^\times|=Q^\ell-Q^{\ell-1}=Q^{\ell-1}(Q-1).
\]
Orbit--stabilizer gives \eqref{eq:socle-first-count}. Expanding
\(L_\ell(x)=\sum_j c_{\ell,j}x^j\), summing over \(r\) and taking
formal exponentials gives \eqref{eq:socle-first-zeta}. Its coefficient
of \(T\) in the logarithm is \(L_\ell(q)>0\), so the quotient is
not one.
\end{proof}

For \(A=\F_q[t]/(t^\ell)\), this is the local one-point case of
Proposition~\ref{thm:layer}. The next family illustrates the different
threshold beyond the curvilinear class.

\subsection{An obstruction on integral singular curves}

\begin{proposition}[Delayed detection on integral singular curves]
\label{prop:sing-delayed-family}
For each integer \(m\ge2\), set
\[
 \begin{aligned}
 C_m&=V(z,y^m-x^{m+1}),\\
 \Gamma_m&=V(x^m,z),\\
 \Gamma'_m&=V(x^m,z-x^{m-1}y^{m-1})
 \end{aligned}
 \qquad\text{in }\A^3_{\F_q}.
\]
The curve \(C_m\) is geometrically integral, and its finite
intersections with the other two curves have coordinate algebras
\[
 A_m=\F_q[x,y]/(x^m,y^m),\qquad
 B_m=A_m/(x^{m-1}y^{m-1}).
\]
Their lengths are \(m^2\) and \(m^2-1\), and
\begin{align}
 Z_n(A_m,T)&=Z_n(B_m,T)\qquad(1\le n<m^2),
 \label{eq:sing-family-equal}\\
 N_{m^2,r}(A_m)-N_{m^2,r}(B_m)&=L_{m^2}(q^r)>0
 \qquad(r\ge1). \label{eq:sing-family-first}
\end{align}
\end{proposition}
\begin{proof}
The parametrization \(x=t^m\), \(y=t^{m+1}\) identifies the plane
curve algebra with \(\F_q[t^m,t^{m+1}]\). Since \(m\) and \(m+1\)
are coprime, its defining ideal is \((y^m-x^{m+1})\), and the same
description after extending the ground field proves geometric
integrality. Both first partial derivatives of this equation vanish
at the origin, so this is a singular point. The two cutting curves
are pure one-dimensional schemes with coordinate algebra
\(\F_q[x,y]/(x^m)\), and the intersections are supported only at
the origin. Reducing the curve equation modulo \(x^m\) gives
\(y^m=0\), proving the asserted presentations.

The monomials \(x^iy^j\), \(0\le i,j<m\), form a basis of \(A_m\).
They give its length. An element annihilated by
both \(x\) and \(y\) is a multiple of \(x^{m-1}y^{m-1}\), so
\(A_m\) has one-dimensional socle and is Gorenstein. Its quotient
by the socle is exactly \(B_m\). The last two assertions now follow from
Theorem~\ref{thm:socle-visibility}.
\end{proof}

This is a precise obstruction to extending the radical-truncation
conclusion of Theorem~\ref{thm:single} to arbitrary finite schemes.
The radicals of both \(A_m\) and \(B_m\) have zero
\((2m-1)\)-st power. Their truncations at \(2m-1\) are therefore
the whole algebras, which have different lengths. Yet
\(2m-1<m^2\), and their size-\((2m-1)\) zeta functions agree.
For \(m=2\), the pair is
\[
 A_2=\F_q[x,y]/(x^2,y^2),\qquad
 B_2=\F_q[x,y]/(x^2,xy,y^2).
\]
Their first three zeta functions coincide, and their counts first differ
in size four by
\[
 L_4(Q)=Q^3(Q^2-1)(Q^3-1)(Q^4-1).
\]
Multiplication by \(x\) and \(y\) on the regular module of \(A_2\)
already exhibits the distinction: the operators commute and square to
zero, but their product sends \(1\) to \(xy\ne0\).

These are finite scheme-theoretic intersections. They need not be Cartier
divisors on the singular curve: for \(m=2\), the second intersection has
ideal \((x^2,xy)\) on the cusp, which needs two generators at the origin.
The examples show failure of reconstruction from one prescribed size;
they are distinguished at a later size, explicitly identified above.

\end{document}